\documentclass[11pt,a4paper]{article}
\usepackage[margin=24mm]{geometry}
\usepackage{amsmath,amssymb,amsthm,booktabs,array,mathtools}
\usepackage[hidelinks]{hyperref}
\usepackage{microtype}
\input{glyphtounicode}
\newtheorem{theorem}{Theorem}[section]
\newtheorem{proposition}[theorem]{Proposition}
\newtheorem{lemma}[theorem]{Lemma}
\newtheorem{corollary}[theorem]{Corollary}
\theoremstyle{remark}\newtheorem{remark}[theorem]{Remark}
\newcommand{\Z}{\mathbb Z}\newcommand{\F}{\mathbb F}
\newcommand{\lcm}{\operatorname{lcm}}
\title{Uniform index obstructions for perfect powers in norm-one Lehmer sequences}
\author{Yousof Gheisari\\[3pt]\small Department of Mathematics, Bu. C., Islamic Azad University, Bushehr, Iran\\\small\texttt{yousof@iau.ac.ir}}\date{}
\begin{document}
\maketitle
\begin{abstract}
For each integer $P\ge3$, consider the sequence on positive odd indices defined by $U_1=1$, $U_3=P-1$ and $U_{m+2}=PU_m-U_{m-2}$. We obtain restrictions on solutions of $U_m=y^q$, uniform in $P$ and valid for arbitrary integer exponents $q\ge2$. For odd divisors $3\le a<b$ of $m$ coprime to $y$, we prove $q<\operatorname{lcm}((a-1)/2,(b-1)/2)$. A prime $p\ge5$ cannot divide $m$ to the third power if $q\ge p(p^2-1)/2$, even when $p\mid y$. The proof cancels the exceptional prime in a ratio of three consecutive composition factors; the restrictions are particularly relevant for odd exponents. We also exclude indices divisible by nine when $3\nmid P+2$, and obtain explicit bounds on both $P$ and $m$ for specified divisor--exponent pairs. For each fixed bound on the largest prime factor of the index, the parameters admitting a nontrivial power form a set of natural density zero. Specializing to $P=4A+2$ gives restrictions for $Ax^2+1=(A+1)y^{2q}$, including exact finite certificates for $A=2$.
\end{abstract}
\noindent\textbf{Keywords:} Lehmer sequences; perfect powers; Chebyshev polynomials; exponential Diophantine equations.\\
\textbf{MSC 2020:} Primary 11D61; secondary 11B39, 11D45.
\section{Introduction}
Let $A$ be a positive integer, put $C=A+1$ and $\alpha=\sqrt C+\sqrt A$, and define
\[
L_m^{(A)}=\frac{\alpha^m+\alpha^{-m}}{2\sqrt C}\qquad(m\ge1\text{ odd}).
\]
The terms are positive integers and form the odd part of a Lehmer sequence. We are concerned with the equation
\begin{equation}\label{powerproblem}
L_m^{(A)}=y^q,\qquad y\in\Z_{>0},\quad q\in\Z_{\ge2},
\end{equation}
where $A$ is allowed to vary. The Pell parametrization in Section~2 identifies this problem with positive solutions of $Ax^2+1=Cy^{2q}$. We work more generally with the norm-one family
\[
\lambda=\frac{P+\sqrt{P^2-4}}2,\qquad U_m(P)=
\frac{\lambda^{m/2}+\lambda^{-m/2}}{\lambda^{1/2}+\lambda^{-1/2}},
\quad P\in\Z,\ P\ge3,\ m\ge1\text{ odd}.
\]
Thus $U_1=1$, $U_3=P-1$, $U_{m+2}=PU_m-U_{m-2}$, and $U_m(4A+2)=L_m^{(A)}$. The pair $(\sqrt\lambda,-1/\sqrt\lambda)$ is a Lehmer pair, since the squares of its sum and difference are $P-2$ and $P+2$ and its product is $-1$. Put
\[
 Z_m=\frac{\lambda^{m/2}-\lambda^{-m/2}}{\lambda^{1/2}-\lambda^{-1/2}}.
\]
It is integral by the same recurrence with $Z_1=1$, $Z_3=P+1$. Squaring the numerators gives $(P+2)U_m^2-(P-2)Z_m^2=4$ (cf. \cite[(3.6)]{TV2024}). Thus $U_m=y^q$ gives $(P+2)y^{2q}-(P-2)Z_m^2=4$; at $P=4A+2$ this is the stated Pell-type equation. We use only this implication for general $P$. For example, $U_5(37)=37\cdot36-1=1331=11^3$, with $Z_5(37)=1405$.

The occurrence of powers in recurrence sequences has been studied extensively. Peth\H{o} \cite{Petho} and Shorey--Stewart \cite{SS} established finiteness results for binary recurrences under suitable hypotheses; see also \cite{ST,BK}. The Fibonacci and Lucas perfect powers were classified by Bugeaud, Mignotte and Siksek \cite{BMS}; in particular, $U_m(3)$ is the odd-index Fibonacci subsequence (by the recurrence), so this specialization is already covered by their classification. Related fixed-recurrence problems were treated in \cite{BLMS}. Bennett \cite{Bennett} considered powers in Pell equations, while Bennett, Patel and Siksek \cite{BPS2019} studied shifted powers in Lucas--Lehmer sequences. For results concerning squares in parametric recurrence families, see Ribenboim and McDaniel \cite{RM} and the recent work of Voutier \cite{Voutier24,Voutier26}. These studies investigate squares in families arising from generalized Pell equations. Products of terms and related power conditions have also been studied in \cite{Products,Almost,LucaShorey}.

The quartic subproblem is directly connected with earlier work on $(A+1)Y^4-AX^2=1$. In fact, the polynomials $V_{2k+1}(t)$ in \cite[(2.4)]{TVW} coincide with $L_{2k+1}^{(A)}$ at $t=A$. Their Theorem~2.1 and Corollary~2.1 imply that for $A>1$ a nontrivial square term must have a prime index congruent to $3$ modulo $4$. For $A=1$ the odd terms are ordinary Pell numbers; Cohn's result \cite{CohnPell} and the classical Pell-square classification give the sole nontrivial perfect power $L_7^{(1)}=169$. Bennett, Togb\'e and Walsh \cite[Theorem~1.2]{BTW} classify squares throughout the subfamily $A=b(b+1)$, and Akhtari \cite{Akhtari} gives a general upper bound of two positive solutions for fixed coefficients in the quartic equation. More directly, writing $v_0=0$, $v_1=1$ and $v_{j+2}=Pv_{j+1}-v_j$, our $U_{2j+1}(P)=v_{j+1}-v_j=t_j(P,-1)$ uses the notation of Tzanakis and Voutier \cite[Section~3]{TV2024}. Their Lemma~6.12 shows that for even $P>2$ and $j>1$ a square requires $P\equiv2\pmod4$, $j$ odd, and either $(j,P)=(3,6)$ or $2j+1$ a prime at least $19$; there is at most one such $j$ for fixed $P$. Thus for even $P$ the even-exponent composite-index exclusions below are covered by earlier results. Our contribution is the uniform divisor-dependent restrictions for arbitrary exponents, particularly odd exponents; we do not claim the earlier even-exponent exclusions as new.

General finiteness theorems for a fixed recurrence \cite{Petho,SS} depend on $P$ and rest on linear forms in logarithms, with very large constants. The restrictions proved here are elementary, explicit and independent of $P$. For instance, for every $P\ge3$ and every exponent $q\ge2$, a perfect power $U_m(P)=y^q$ with $\gcd(y,15)=1$ cannot have $15\mid m$ (Corollary~\ref{mixed}); if $13\nmid y$ and $q$ is even or divisible by three, then $13\nmid m$ (Theorem~\ref{thirteen}).

Our objective is to obtain explicit restrictions on index divisors independently of $P$, rather than classify powers in an individual recurrence. The existence of primitive divisors \cite{BHV} alone does not ensure a prime divisor of valuation one. Instead, we compare factors supplied by the composition law. If the factors are powers, their ratios must satisfy discrete arithmetic constraints; hyperbolic estimates force incompatible bounds on those ratios. In a prime-power tower, a balanced product also permits cancellation of the exceptional prime. The following theorem collects the principal restrictions; the two-divisor inequality and the balanced prime-tower ratio are the central arguments.
\begin{theorem}\label{main}
Let $P\ge3$ be an integer and suppose $U_m(P)=y^q$ with $m$ positive and odd, $y\ge1$ and $q\ge2$ integers.
\begin{enumerate}
\item If $3\nmid P+2$, then $9\nmid m$ (Theorem~\ref{threepower}).
\item If $3\le a<b$ divide $m$ and $\gcd(y,ab)=1$, then $q<\lcm((a-1)/2,(b-1)/2)$ (Theorem~\ref{twodiv}).
\item For each prime $p\ge5$, if $p\nmid y$ and $q\ge p(p-1)/2$, then $p^2\nmid m$. Unconditionally in $y$, $q\ge p(p^2-1)/2$ implies $p^3\nmid m$; if additionally $p\mid P+2$, then $p\nmid m$. For $p=3$, $q\ge12$ implies $81\nmid m$ (Theorems~\ref{squareobs}, \ref{cubeobs}, Corollary~\ref{exception}).
\item If $q\mid d$, $2d+1\mid m$ and $\gcd(y,2d+1)=1$, then $P+2\le M(d,q)$ and
\[
m\le(2d+1)\left(1+\frac{\log(M(d,q)/5)}{\log2}\right),
\]
with $M(d,q)$ explicitly computable (Theorem~\ref{parameter}).
\end{enumerate}
\end{theorem}
All four assertions are independent of finite searches. Theorem~\ref{density} also gives density zero for parameters admitting nontrivial powers at indices with bounded largest prime factor. The polynomial-gap certificates of Theorems~\ref{thirteen} and~\ref{latticecases} also apply throughout this larger family.

Sections 2 and 3 establish the parametrization and the divisibility facts used in the proofs. Section 4 treats small indices and largest-prime restrictions. Sections 5 and 6 prove the two-divisor and prime-power obstructions, including the cancellation of an exceptional prime. Section 7 gives polynomial-gap arguments and effective parameter bounds. Section 8 applies the results to $A=2$, with exact finite computations. The classical quartic result of Bumby \cite{Bumby} is used only as background.

\section{The Pell parametrization}
Set $C=A+1$, $D=AC$, $\alpha=\sqrt C+\sqrt A$ and $\beta=\sqrt A-\sqrt C=-\alpha^{-1}$. For odd positive $r$ write
\begin{equation}
L_r^{(A)}=\frac{\alpha^r+\alpha^{-r}}{2\sqrt C},\qquad
X_r^{(A)}=\frac{\alpha^r-\alpha^{-r}}{2\sqrt A}.\label{Ldef}
\end{equation}
The $L_r$ coincide with the odd-index Lehmer terms $(\alpha^r-\beta^r)/(\alpha-\beta)$. Both sequences consist of positive integers. They obey the recurrence with coefficient $4A+2$ on successive odd indices, with $L_1=1$, $L_3=4A+1$, $X_1=1$, and $X_3=4A+3$.
\begin{theorem}
For every integer $n\ge1$, every integer solution of $Ax^2+1=Cy^{2n}$ arises from an odd $r\ge1$ such that $L_r^{(A)}=|y|^n$ and $|x|=X_r^{(A)}$, with independent signs for $x,y$.
\end{theorem}
\begin{proof}
Here $D=A(A+1)$ is nonsquare. In the order $\Z[\sqrt D]$ the least real unit $>1$ of norm one is $\epsilon=2A+1+2\sqrt D$: a unit with positive coefficient of $\sqrt D$ equal to one would require $D+1$ to be a square, which lies strictly between $A^2$ and $(A+1)^2$. The coefficient two gives the displayed unit. For a positive solution $(x,Y)$, $Y=|y|^n$, the quotient
\[ (Y\sqrt C+x\sqrt A)/\alpha=CY-Ax+(x-Y)\sqrt D\]
is a positive norm-one unit and is at least one. Thus it is $\epsilon^k=\alpha^{2k}$ for some $k\ge0$. Comparison of coefficients yields \eqref{Ldef}; the converse follows from the norm identity. There is no zero solution for this subfamily.
\end{proof}

\section{Divisibility properties of the Lehmer terms}
\begin{lemma}[Composition]
For odd positive $r,k$, set $A'=A(X_r^{(A)})^2$. Then
\begin{equation}L_{rk}^{(A)}=L_r^{(A)} L_k^{(A')},\qquad A'+1=C(L_r^{(A)})^2.\label{composition}\end{equation}
\end{lemma}
\begin{proof}
The norm identity gives the second equality. Moreover $\sqrt{A'+1}+\sqrt{A'}=\alpha^r$. Substitution into \eqref{Ldef} gives the first.
\end{proof}
\begin{lemma}[Valuation lifting]
For any odd prime $p\mid L_r^{(A)}$ and odd positive $k$,
\begin{equation}v_p(L_{rk}^{(A)})=v_p(L_r^{(A)})+v_p(k).\label{lift}\end{equation}
\end{lemma}
\begin{proof}
For odd $j$, binomial expansion gives
\begin{equation}L_j^{(a)}=\sum_{h=0}^{(j-1)/2}\binom j{2h+1}(a+1)^h a^{(j-1)/2-h}.\label{binom}\end{equation}
In \eqref{composition}, put $a=A'$; then $p^2\mid a+1$. For odd $j$ the term of the binomial expansion with index $h\ge1$ has valuation at least $2h+v_p(j)-v_p(2h+1)>v_p(j)$, using $\binom{j}{i}=(j/i)\binom{j-1}{i-1}$ and $v_p(2h+1)<2h$. The initial term $ja^{(j-1)/2}$ has valuation exactly $v_p(j)$. Hence $v_p(L_j^{(A')})=v_p(j)$, and composition with $j=k$ proves the result.\end{proof}
\begin{theorem}[Largest-prime-index reduction]\label{largest}
Suppose $L_m^{(A)}=y^q$, $m>1$ odd, $q$ prime, and let $r$ be the largest prime factor of $m$. Then:
\begin{enumerate}
\item if $r\nmid C$, $L_r^{(A)}=w^q$;
\item if $r\mid C$ and $r\ge5$, $L_r^{(A)}=r w^q$ and $q\mid v_r(m)$;
\item if $r=3\mid C$, write $e=v_3(4A+1)$; then $L_3^{(A)}=3^e w^q$ and $q\mid e+v_3(m)-1$.
\end{enumerate}
Here $w$ is a positive integer, and in the first case $w>1$.
\end{theorem}
\begin{proof}
All terms are odd, and \eqref{binom} gives $L_r\equiv1\pmod p$ if $p\mid A$. If $p\mid C$ and $p\mid L_r$, then \eqref{binom} implies $p=r$. If $p\nmid 2AC$ and $p\mid L_r$, take $\epsilon=\alpha^2$ in the quadratic algebra over $\F_p$ and put $\gamma=-\epsilon$. Then $\gamma^r=1$ and $\gamma\ne1$ (otherwise $\epsilon=-1$, which is impossible because the coefficient $2$ of $\sqrt D$ in $\epsilon$ is nonzero modulo $p$). As $r$ is prime, $\gamma$ has order $r$. It lies in $\F_p^\times$ or in the norm-one subgroup of $\F_{p^2}^\times$, according to the sign of $(D/p)$. Consequently
\[ r\mid p-\left(\frac Dp\right),\qquad p\ge 2r-1>r.\]
Such a $p$ cannot divide $m/r$. By \eqref{lift} its valuation in $L_r$ is a multiple of $q$. In the exceptional case $p=r\mid C$, $r\ge5$, the first term of \eqref{binom} has valuation one, all intermediate terms have valuation at least two, and the last has valuation at least $(r-1)/2\ge2$. Thus $v_r(L_r)=1$. Formula \eqref{lift} yields $q\mid v_r(m)$. For $r=3$ use $L_3=4A+1$ directly and apply \eqref{lift}.\end{proof}
\begin{remark}\label{exceptionalremark}
In case 2 the reduced equation $L_r=r w^q$ is not an ordinary perfect-power equation; a computational sieve must treat it separately, as in Proposition~\ref{certified}.
\end{remark}

\begin{theorem}[Prime-power tower restriction]\label{tower}
Let $L_m^{(A)}=y^q$, where $m>1$ is odd and $q$ is prime. Let $r$ be the largest prime dividing $m$, let $t=v_r(m)$, and put $e=v_r(L_r)$. For $1\le j\le t$,
\[
 v_r(L_{r^j})=\begin{cases}0,&r\nmid A+1,\\ e+j-1,&r\mid A+1,\end{cases}
 \qquad L_{r^j}/r^{v_r(L_{r^j})}=w_j^q
\]
for a positive integer $w_j$.
\end{theorem}
\begin{proof}
If $r\mid A+1$, the valuation formula follows from \eqref{lift}. If $r\nmid A+1$, reduction of the binomial formula modulo $r$ when $r\mid A$, or the order argument in Theorem~\ref{largest} when $r\nmid A(A+1)$, shows that $r$ cannot divide $L_{r^j}$: an odd positive power of $r$ cannot divide $r-1$ or $r+1$. For a prime $p\ne r$ dividing $L_{r^j}$, the binomial formula excludes $p\mid A$ and excludes $p\mid A+1$, since in the latter case $p$ must divide $r^j$. All terms are odd. In the remaining case the order of $-\alpha^2$ in the finite quadratic algebra is a nontrivial power of $r$, so $r\mid p-(D/p)$ and $p\ge2r-1>r$. Hence $p\nmid m/r^j$ and \eqref{lift} implies $v_p(L_{r^j})=v_p(L_m)\equiv0\pmod q$. This proves the assertion.
\end{proof}

\paragraph{Examples of the reduction.}
For $A=182$, the index-three term is $L_3=729=9^3$, with $X_3=731$; indeed $182\cdot731^2+1=183\cdot9^6$. Here $3\mid A+1$, and $e=v_3(L_3)=6$, so the exceptional valuation condition holds with $q=3$ and $v_3(m)=1$. For $A=6$, $L_3=25=5^2$ and $X_3=27$, an ordinary case with $3\nmid A+1$. The composition formula \eqref{generalcomp} with $t=3$ gives $L_9=25(4\cdot7\cdot25^2-3)=437425$; the factor $17497$ lies strictly between $132^2$ and $133^2$. Thus $A=6$ gives no solution at index nine, in accordance with Theorem~\ref{threepower} below.

\section{Small indices and largest-prime restrictions}\label{basicobs}
For later use let $F_0(X)=1$, $F_1(X)=X-3$, $F_{d+1}(X)=(X-2)F_d(X)-F_{d-1}(X)$. For $k,t$ odd, $u=k\log\sqrt\lambda$ and $X=4\cosh^2u=(P+2)U_k^2$, the hyperbolic addition formula gives
\begin{equation}\label{generalcomp}
U_{tk}=U_kF_{(t-1)/2}(X),\qquad
F_{(t-1)/2}(4\cosh^2u)=\frac{\cosh(tu)}{\cosh u}.
\end{equation}
Indeed the right-hand side satisfies the recurrence in $d=(t-1)/2$ with coefficient $4\cosh^2u-2$. Thus $F_d$ is monic integral, $F_d(0)=(-1)^d(2d+1)$ by induction, and $\gcd(U_k,U_{tk}/U_k)\mid t$. The dependence of $U_k$ on $P$ is suppressed below when no confusion arises.
\begin{proposition}\label{threed}
If $A+1=3d^2$ and $3\mid d$, then no $L_m^{(A)}$ with $m$ odd and $3\mid m$ is a perfect power $y^n$ with $y>1$ and $n\ge2$.
\end{proposition}
\begin{proof}
Write $m=3k$ and let $q$ be a prime divisor of $n$. The triple-angle identity gives
\[ L_{3k}=L_k(4CL_k^2-3)=3L_k(2dL_k-1)(2dL_k+1).\]
The last two factors are odd and positive, coprime to each other and to $3L_k$. If the product is a $q$th power then both must be $q$th powers, impossible since their difference is two, whereas distinct positive $q$th powers differ by at least $2^q-1\ge3$.\end{proof}
\begin{corollary}\label{atwo}
For $A=2$ and odd prime $q\ge3$, $L_m^{(2)}=y^q$ implies $3\nmid m$ and $3\nmid y$.
\end{corollary}
\begin{proof}
Here $L_3=9$. Reduction of the recurrence modulo three shows $3\mid L_k$ exactly when $3\mid k$. If $m=3k$ and $3\nmid k$, \eqref{lift} gives $v_3(L_m)=2$. Otherwise the last factors in $L_{3k}=3L_k(2L_k-1)(2L_k+1)$ are coprime to each other and to $3L_k$; their difference is two, giving the same contradiction.\end{proof}
\begin{proposition}\label{gap}
Let $t=4A+1$. For every integer $k\ge2$,
\[ t^k<L_{2k+1}^{(A)}<(t+1)^k.\]
In particular $L_{2k+1}^{(A)}$ cannot be a $k$th power or an $n$th power with $k\mid n$.
\end{proposition}
\begin{proof}
For successive odd terms, $L_{r+2}=(t+1)L_r-L_{r-2}$. Positivity and strict growth give $tL_r<L_{r+2}<(t+1)L_r$ for $r\ge3$. Iterate starting with $L_3=t$.\end{proof}
Thus index five excludes even exponents, index seven excludes exponents divisible by three, and index eleven excludes exponents divisible by five. This does not classify the other exponents at those indices. At index three all solutions are described by $A=(y^n-1)/4$ and $|x|=y^n+2$ (with $y>1$ and $y^n\equiv1\pmod4$). At index five, $L_5=16A^2+12A+1$; for cubes, the further reduction $4L_5+5=(8A+3)^2$ leads to the Mordell equation $Y^2=W^3+80$ with $W=4y$, $Y=4(8A+3)$.

\begin{theorem}[Uniform obstruction at indices divisible by nine]\label{threepower}
Suppose $P\ge3$, $3\nmid P+2$, and $n\ge2$. If $U_m(P)=y^n$ for odd $m$ and positive integer $y$, then $9\nmid m$. In particular, when $m=3^t$, $t\ge1$, all solutions have $t=1$ and $P-1=y^n$. Conversely this last relation gives a solution at $m=3$.
\end{theorem}
\begin{proof}
Let $q$ be a prime divisor of $n$. If $3\nmid P+2$, then $P\equiv0$ or $2\pmod3$. In the first case the recurrence satisfies $U_{j+4}\equiv-U_j\pmod3$; in the second all terms are $1$ modulo three. Hence $3\nmid U_j$ for all odd $j$.
Suppose $m=9k$ with $k$ odd. Define
\[
 K_1=(P+2) U_k^2-3,\qquad K_2=(P+2) U_{3k}^2-3.
\]
By the composition identity, $U_{3k}=U_k K_1$ and $U_{9k}=U_{3k}K_2$. Since $\gcd(U_k,K_1)=\gcd(U_k,3)=1$ and $\gcd(U_{3k},K_2)=\gcd(U_{3k},3)=1$, all three positive factors $U_k,K_1,K_2$ are pairwise coprime. Therefore $K_1=w^q$ and $K_2$ is also a $q$th power, for $w>1$. But
\[
 K_2=(K_1+3)K_1^2-3=w^{3q}+3w^{2q}-3.
\]
If $q\ge3$, then $q w^{3q-3}\ge3w^{2q}$, so the binomial theorem gives
\[
 (w^3)^q<K_2<(w^3+1)^q.
\]
If $q=2$ and $w$ is even, put $z=w^3+3w/2$. Then $z^2-K_2=9w^2/4+3>0$ and $K_2-(z-1)^2=2w^3-9w^2/4+3w-4>0$ for $w\ge2$. This excludes even $w$. If $q=2$ and $w$ is odd, then $w\ge3$. Set $z=w^3+(3w-1)/2$. Then
\[
4(K_2-z^2)=4w^3-9w^2+6w-13>0,
\qquad (z+1)^2-K_2=w^3+\frac{(3w+1)^2}{4}+3>0.
\]
The first inequality follows from $4w-9\ge3$ and $6w-13>0$. Hence $z^2<K_2<(z+1)^2$, also a contradiction. This proves $9\nmid m$ for every $n\ge2$. The last assertion follows from the identity $U_3=P-1$.
\end{proof}

For $A=2$, Bumby's theorem \cite{Bumby} gives $(|x|,|y|)=(1,1),(11,3)$ at $n=2$. For even $n=2m\ge4$, apply that theorem to $Y=|y|^m$; the value $Y=3$ is not an $m$th power. Thus only the trivial solution survives for even $n\ge4$. The odd-exponent problem is not classified here; these observations serve only as background for the restrictions below.

\subsection{Certified exclusion of the largest prime indices five, seven and eleven}
\begin{proposition}[Computational certificate]\label{certified}
Let $1\le A\le100000$, and suppose $L_m^{(A)}=y^n$ with $m>1$ odd, $y>1$ and $n$ having an odd prime divisor. Then the largest prime factor of $m$ is not 5, 7 or 11. No bound on $m$ or $n$ is assumed.
\end{proposition}
\begin{proof}
Let $q\ge3$ be an odd prime dividing $n$, and put $r=\max\{p:p\text{ prime},p\mid m\}$. Theorem~\ref{largest} requires $N=w^q$, where $N=L_r$ if $r\nmid A+1$, and $N=L_r/r$ otherwise (Remark~\ref{exceptionalremark}). For $r=5,7,11$ and $A$ in the stated range the following table gives the complete verification. The entries are calculated from the recurrence, checked against the explicit polynomials
\begin{align*}
L_5&=16A^2+12A+1,\\
L_7&=64A^3+80A^2+24A+1,\\
L_{11}&=1024A^5+2304A^4+1792A^3+560A^2+60A+1.
\end{align*}
For each pair the program tests every odd prime $q\le\lfloor\log_2 N\rfloor$; larger $q$ cannot occur for an integer base $w\ge2$. A binary search finds successive positive integers $b,b+1$ with $b^q<N<(b+1)^q$. The supplementary independent check uses the displayed polynomials rather than the recurrence, checks divisibility before exceptional division, and tests perfect powers using exact integer roots. The supplied \texttt{root\_certificate.py} and its output record the complete finite computation. The numbers of exact root tests are given in the table. No exception occurs.
\end{proof}
\begin{table}[htbp]\centering\caption{Complete exact-root certificate for $1\le A\le100000$.}\small
\begin{tabular}{rrrrr}\toprule
$r$&Ordinary&Exceptional&Total pairs&Root tests\\\midrule
5&80000&20000&100000&982899\\
7&85715&14285&100000&1414847\\
11&90909&9091&100000&2181069\\\midrule
Total&256624&43376&300000&4578815\\\bottomrule
\end{tabular}
\end{table}

The equations $L_r=w^q$ and $L_r=rw^q$ for $r=5,7,11$ and all $A$ remain open, in particular the exceptional cubic case at $r=7$. The ordinary cubic case at $r=7$ and the ordinary fifth-power case at $r=11$ already follow from Proposition~\ref{gap}.

\begin{proposition}[Uniform valuation obstructions]\label{localclasses}
For any odd prime $r\ge5$ and prime $p\equiv1\pmod r$, let $\zeta$ run over the nonidentity $r$th roots of unity in $\F_p$. Put
\[
a_\zeta\equiv-\frac{\zeta+\zeta^{-1}+2}{4}\pmod p.
\]
There are $(r-1)/2$ distinct residues $a_\zeta$ (identify $\zeta$ with its inverse). Each has exactly one lift modulo $p^2$ at which $p^2\mid L_r^{(A)}$. For every other lift, $v_p(L_r^{(A)})=1$, and no solution $L_m^{(A)}=y^n$ with $n\ge2$ can have largest prime index $r$. The analogous conclusion holds if $p\equiv-1\pmod r$, using roots in the norm-one subgroup of $\F_{p^2}^\times$.
\end{proposition}
\begin{proof}
The polynomial $L_r$ has degree $(r-1)/2$ and leading coefficient $4^{(r-1)/2}$. The identity $\gamma=-\alpha^2$ gives $\gamma+\gamma^{-1}=-(4A+2)$; the zero condition for $L_r$ away from $2A(A+1)$ is precisely that $\gamma$ be a nonidentity $r$th root of unity. For $p\equiv-1\pmod r$ the Frobenius sends $\zeta$ to $\zeta^{-1}$, so the indicated residues lie in $\F_p$ as well. Neither $0$ nor $-1$ occurs, since $\zeta\ne\pm1$. Distinct inverse pairs give distinct residues, accounting for all roots of the polynomial. Each root is simple because the leading coefficient is a unit and the number of roots equals the degree. The elementary Hensel step gives exactly one lift with valuation at least two. Every other lift has valuation one. Since $p>r$, if $r$ is the largest prime factor of $m$ the lifting identity preserves this valuation from $L_r$ to $L_m$, contradicting $n\ge2$.
\end{proof}
For example, $r=5,p=11$ gives roots $6,7$ modulo 11 with exceptional lifts $39,51$ modulo 121; $r=7,p=13$ gives roots $1,4,10$ with lifts $1,49,160$ modulo 169; and $r=11,p=23$ gives roots $10,14,19,20,21$ with lifts $21,158,249,267,493$ modulo 529. These lists are independently checkable by polynomial substitution. The respective exclusion proportions are $20/121,36/169,110/529$. The Chinese remainder theorem gives $79200$ classes modulo $10817521$ (density $7200/983411$) for which all three largest prime indices are excluded simultaneously, without a bound on $A$ or $n$. These local certificates complement Proposition~\ref{certified}. The use of ranks of apparition and Hensel lifting is classical; compare the valuation formulas in \cite{Sanna}.

\begin{theorem}[Density-zero exceptional parameter sets]\label{density}
Fix an integer $B\ge3$. The set of integers $P\ge3$ for which there exist an odd $m>1$ with all prime divisors at most $B$, and integers $y>1$, $q\ge2$ satisfying $U_m(P)=y^q$, has natural density zero.
\end{theorem}
\begin{proof}
For an odd prime $r$, let $E_r$ be the set of parameters for which such a perfect power occurs at an index whose largest prime factor is $r$. For each prime $p\equiv1\pmod r$, necessarily $p>r$. The monic polynomial $U_r(P)=F_{(r-1)/2}(P+2)$ has precisely $(r-1)/2$ simple roots $P=-(\zeta+\zeta^{-1})$ in $\F_p$, where $\zeta$ runs over nonidentity $r$th roots of unity, identified in inverse pairs. To see this, substitute $P=\lambda+\lambda^{-1}$ with $\lambda=-\zeta$ in the polynomial identity $U_r(P)=\lambda^{-(r-1)/2}(\lambda^r+1)/(\lambda+1)$. Distinct inverse pairs give distinct roots, exhausting the degree. Hensel lifting excludes $(r-1)(p-1)/2$ classes modulo $p^2$ on which $v_p(U_r)=1$. By \eqref{generalcomp}, $\gcd(U_r,U_m/U_r)\mid m/r$; since $p>r$, the valuation remains one for every index whose largest prime factor is $r$.

For any finite subset $\mathcal S$ of these primes, the Chinese remainder theorem therefore gives
\[
\limsup_{X\to\infty}\frac{\#(E_r\cap[1,X])}{X}
\le \prod_{p\in\mathcal S}
\left(1-\frac{(r-1)(p-1)}{2p^2}\right).
\]
The series $\sum_{p\equiv1\pmod r}1/p$ diverges by the reciprocal-prime form of Dirichlet's theorem (or Mertens' theorem for progressions \cite{Williams}). Since $(p-1)/p^2\ge 1/(2p)$, enlarging $\mathcal S$ makes the product tend to zero. Hence $E_r$ has natural density zero. Finally the required set is the finite union of $E_r$ over odd primes $r\le B$, so has density zero as well. The same holds for parameters $A$ on restricting to $P=4A+2$, since the count up to $A=X$ is bounded by the general count up to $P=4X+2$.
\end{proof}
The theorem is uniform in the exponent and index but requires a fixed bound $B$. It does not exclude a density-positive union over all primes $r$. The passage from the finite congruence classes to natural density uses only classical prime distribution and the local valuation criterion.

\section{Two-divisor and prime-square obstructions}
The standard composition and trigonometric identities for Chebyshev polynomials may be found in \cite{Mason,Rivlin}. Here they are used to compare the growth of two integer factors of a Lehmer term.
For odd $t\ge1$ put $\Phi_t(H)=T_t(\sqrt H)/\sqrt H$, where $T_t$ is the Chebyshev polynomial of the first kind. This is an integer polynomial of degree $(t-1)/2$ with constant term $(-1)^{(t-1)/2}t$. For $u=k\log\sqrt\lambda$ and $H=(P+2)U_k^2/4=\cosh^2 u$, the composition identity takes the form
\[
 U_{tk}=U_k\Phi_t(H),\qquad \Phi_t(H)=\frac{\cosh(tu)}{\cosh u}.
\]
In particular $\gcd(U_k,\Phi_t(H))\mid t$, and $\Phi_t(H)=F_{(t-1)/2}(4H)$ with $F_d$ as in \eqref{generalcomp}. In Sections~5--7, $P\ge3$ and $q\ge2$ are integers, and $m$ is positive and odd.

\begin{theorem}[Two-divisor obstruction]\label{twodiv}
Suppose $U_m=y^q$, and let $3\le a<b$ be odd divisors of $m$ with $\gcd(y,ab)=1$. Write $d=(a-1)/2$, $e=(b-1)/2$. Then
\[
 q<\operatorname{lcm}(d,e).
\]
More precisely, with $h=\operatorname{lcm}(a,b)$, $k=m/h$, $g=\gcd(d,e)$, $\delta=d/g$ and $\eta=e/g$, the integer $w$ defined by $\Phi_a((P+2)U_k^2/4)=w^q$ satisfies
\begin{equation}\label{quantgap}
 q w^{q/d-\eta}<(\eta-\delta)(1+w^{-\eta}).
\end{equation}
\end{theorem}
\begin{proof}
The divisors $a,b$ need not be prime. Since $h$ and $ab$ have the same prime divisors, $\gcd(y,h)=1$. For each $j\in\{k,ak,bk\}$, the quotient $U_m/U_j$ is an integer and its greatest common divisor with $U_j$ divides $m/j$, which divides $h$. Both factors divide $y^q$ and $\gcd(y,h)=1$. They are therefore coprime and $U_j$ is a $q$th power. With $H=(P+2)U_k^2/4$, it follows that $\Phi_a(H)=w^q$ and $\Phi_b(H)=v^q$ for positive integers $w,v$, with $w\ge2$.
The function $f(t)=\log\cosh(tu)$ is strictly convex, since $f''(t)=u^2\operatorname{sech}^2(tu)>0$. Comparing the slopes of its secants from $1$ to $a$ and from $1$ to $b$ gives
\[\mathcal R=\delta\log \Phi_b(H)-\eta\log \Phi_a(H)>0.\]
Put $\tau=e^{-2u}$. As $\Phi_t(H)=\tau^{-(t-1)/2}(1+\tau^t)/(1+\tau)$, cancellation of the terms in $\log\tau$ gives
\[
 \mathcal R=(\eta-\delta)\log(1+\tau)+\delta\log(1+\tau^b)-\eta\log(1+\tau^a)<(\eta-\delta)\tau.
\]
Moreover $w^q=\Phi_a(H)<\tau^{-d}$, hence $\tau<w^{-q/d}$. Since $v^\delta>w^\eta$ and both are integers, $v^\delta\ge w^\eta+1$. Using $\log(1+x)\ge x/(1+x)$ gives
\[
 \frac{q}{w^\eta+1}\le q\log(v^\delta/w^\eta)=\mathcal R<(\eta-\delta)w^{-q/d}.
\]
This is \eqref{quantgap}. If $q\ge d\eta$, its left side is at least $d\eta$, whereas its right side is at most $(\eta-1)(1+2^{-\eta})<\eta\le d\eta$, a contradiction.
\end{proof}

\begin{corollary}\label{mixed}
If $U_m=y^q$ and $\gcd(y,91)=1$, then $91\nmid m$ for $q\ge6$. If $\gcd(y,15)=1$, then $15\nmid m$ for every $q\ge2$.
\end{corollary}
\begin{proof} Apply Theorem~\ref{twodiv} to $(a,b)=(7,13)$, for which $\operatorname{lcm}(3,6)=6$, and $(3,5)$, for which $\operatorname{lcm}(1,2)=2$.\end{proof}

\begin{theorem}[Prime-square obstruction]\label{squareobs}
Let $p\ge5$ be prime. If $U_m=y^q$, $p\nmid y$ and $q\ge p(p-1)/2$, then $p^2\nmid m$.
\end{theorem}
\begin{proof}
Suppose $m=p^2k$, put $H=(P+2)U_k^2/4$, $B=\Phi_p(H)$ and $J=\Phi_p(HB^2)$. Then $U_m=U_kBJ$. Their pairwise greatest common divisors divide $p$, by the constant term identity; hence $B=w^q$, $J=z^q$ with $w\ge2$.
Write $d=(p-1)/2$. The roots of $\Phi_p$ are the numbers $\theta_j=\cos^2((2j-1)\pi/(2p))$, $1\le j\le d$, all in $(0,1)$. Its leading coefficient is $4^d$. Thus
\[
 \frac{J}{B^p}=\prod_{j=1}^d\frac{H-\theta_j/B^2}{H-\theta_j}>1.
\]
The hyperbolic formula with $\tau=\lambda^{-k}$ gives
\[
 0<\log(J/B^p)=p\log(1+\tau)-(p+1)\log(1+\tau^p)+\log(1+\tau^{p^2})<p\tau.
\]
Since $w^q<\tau^{-d}$ and $z\ge w^p+1$, it follows that
\[
 q w^{q/d-p}<p(1+w^{-p}).
\]
If $q\ge pd$, the left side is at least $2p$, whereas the right side is less than $2p$.
\end{proof}

\begin{corollary}[Small-prime part of the index]\label{smallpart}
For any solution $U_m=y^q$, the divisor
\[
 m_0=\prod_{\substack{p\mid m,\ p\ge5,\ p\nmid y\\p(p-1)\le2q}}p^{v_p(m)}
\]
is either $1$ or a prime.
\end{corollary}
\begin{proof}
Theorem~\ref{squareobs} makes this divisor squarefree. If two distinct primes $p,r$ occur, then $(p-1)(r-1)/4<q$ because $(p-1)^2<2q$ and $(r-1)^2<2q$. This contradicts Theorem~\ref{twodiv}.
\end{proof}

\section{Prime-cube obstructions}
\begin{theorem}[Prime-cube obstruction]\label{cubeobs}
If $U_m=y^q$ and $p\ge5$ is prime, then
\[
 q\ge p(p^2-1)/2\quad\Longrightarrow\quad p^3\nmid m.
\]
No coprimality assumption on $p$ and $y$ is needed. For $p=3$, one has $81\nmid m$ whenever $q\ge12$.
\end{theorem}
\begin{proof}
First assume $p\ge5$ and $m=p^3k$. Put $d=(p-1)/2$, $H_i=(P+2)U_{p^ik}^2/4$ and $B_i=\Phi_p(H_i)$ for $i=0,1,2$. Thus $H_{i+1}=H_i B_i^2$ and $y^q=U_kB_0B_1B_2$. Let $X_i=4H_i=(P+2)U_{p^ik}^2$. If a prime divides $B_i$, it divides $X_j$ for every $j>i$, and $B_j=F_d(X_j)\equiv(-1)^d p$ modulo that prime. The same argument applies to a prime dividing $U_k$. Hence no prime other than $p$ divides two of the four factors.
Modulo $p$, $T_p(X)\equiv X^p$: this follows from $2T_p((z+z^{-1})/2)=z^p+z^{-p}$ and the Frobenius identity in characteristic $p$. Consequently $F_d(X)\equiv X^d\pmod p$ (since $4^d\equiv1\pmod p$). As $X_{i+1}=X_iB_i^2$, either all $X_i$ are divisible by $p$ or none is. When $p\mid X_i$, the nonleading coefficients are divisible by $p$, the constant coefficient is $(-1)^d p$, and $d\ge2$; thus $v_p(B_i)=1$. Therefore there is a common $c\in\{1,p\}$ such that $B_i=c w_i^q$ for positive integers $w_i$.

Let $\tau=\lambda^{-k}\in(0,2/5)$, $G_i=\log(1+\tau^{p^i})$, and form the ratio
\[
 S=\frac{B_1^{p+1}}{B_2 B_0^p}=\left(\frac{w_1^{p+1}}{w_2w_0^p}\right)^q.
\]
The power of $c$ cancels. Since $\log B_i=-dp^i\log\tau+G_{i+1}-G_i$, one has
\[
 \log S=pG_0-(2p+1)G_1+(p+2)G_2-G_3.
\]
For $p\ge3$, this expression is positive: the last two terms have positive sum and
\[
 pG_0-(2p+1)G_1>\tau\left(\frac{p}{1+\tau}-(2p+1)\tau^{p-1}\right)>0,
\]
using $\tau<2/5$ and $(2p+1)4/25<5p/7$. Also, set $R_i=\log B_{i+1}-p\log B_i$. The root factorization argument in the proof of Theorem~\ref{squareobs} (valid for $p\ge3$) shows $R_1>0$, and the hyperbolic formula gives $R_0<p\tau$. Hence $0<\log S=R_0-R_1<p\tau$.

Write $\mu=w_1^{p+1}$, $\nu=w_2w_0^p$. Since $\mu>\nu$ are integers, $\mu\ge \nu+1$, so $\log(\mu/\nu)\ge\log(1+1/\nu)\ge1/(\nu+1)\ge1/\mu$. Moreover $w_1^q\le B_1<\tau^{-dp}$, giving $\mu<\tau^{-dp(p+1)/q}$. Consequently
\[
 p\tau>q\log(\mu/\nu)\ge q/\mu>q\tau^{dp(p+1)/q}.
\]
For $q\ge dp(p+1)$ this implies $p\tau>q\tau\ge p\tau$, a contradiction.

If $p=3$ and $81\mid m$, write $m=27k'$ with $3\mid k'$. Start the same argument at $k'$. Write $k'=3j$. The identity $U_{3j}=U_j((P+2)U_j^2-3)$ shows that $3\mid U_{k'}$ whenever $3\mid P+2$. If instead $3\nmid P+2$ but $3\mid X_0=(P+2)U_{k'}^2$, then $3\mid U_{k'}$. Thus $3\mid X_0$ implies $9\mid X_0$. As $X_{i+1}=X_iB_i^2$, divisibility by nine persists, and $B_i=X_i-3\equiv-3\pmod9$ has valuation one. If $3\nmid X_0$, then $B_0\equiv X_0\not\equiv0\pmod3$, so by induction $3\nmid X_i B_i$ for each $i$. The proof of the ratio inequality therefore applies with $p=3$, $d=1$, giving the threshold $q\ge12$.
\end{proof}

\begin{corollary}\label{exception}
Let $p\ge5$ be prime with $p\mid P+2$. If $U_m=y^q$ and $q\ge p(p^2-1)/2$, then $p\nmid m$.
\end{corollary}
\begin{proof}
If $p\mid P+2$, the constant term identity gives $U_t=F_{(t-1)/2}(P+2)\equiv(-1)^{(t-1)/2}t\pmod p$ for odd $t$, so $p\nmid U_t$ whenever $p\nmid t$. The valuation computation for $\Phi_p$ in Theorem~\ref{cubeobs} gives $v_p(U_p)=1$ and $v_p(F_{(p-1)/2}((P+2)U_j^2))=1$ for every odd $j$. Writing $m=p^a t$ with $p\nmid t$ and iterating composition therefore gives $v_p(U_m)=a=v_p(m)$. Hence $p\mid m$ would imply $v_p(m)=qv_p(y)\ge q\ge3$, contradicting that theorem.
\end{proof}

\section{Polynomial gaps and effective parameter bounds}
Recall the monic integer polynomials $F_d(X)=\Phi_{2d+1}(X/4)$ of \eqref{generalcomp}, with $F_0=1$, $F_1=X-3$, $F_{d+1}=(X-2)F_d-F_{d-1}$. Their simple roots are all in $(0,4)$. The degree-th power gap follows from the same recurrence inequality for $U_{2d+1}(X-2)$ when $X\ge5$. We use instead rational approximations of lower-degree roots, to exclude powers whose exponent is a proper divisor of the degree.

\begin{theorem}[A uniform obstruction at index thirteen]\label{thirteen}
If $U_m(P)=y^q$, $13\nmid y$ and $\gcd(q,6)>1$, then $13\nmid m$.
\end{theorem}
\begin{proof}
The recurrence gives
\[
 F_6(X)=X^6-13X^5+65X^4-156X^3+182X^2-91X+13.
\]
Write $Q=X^2-13X/3+26/9$ and $R=X^3-13X^2/2+91X/8-65/16$. For $X\ge8$, put $t=X-8$. Direct expansion gives the following four polynomials:
\begin{align*}
729(F_6-Q^3)&=351t^3+4212t^2+12753t+4069,\\
27((Q+1/9)^3-F_6)&=9t^4+197t^3+1650t^2+6306t+9226,\\
256(R^2-F_6)&=52t^2+468t+1313,\\
256(F_6-(R-1/16)^2)&=32t^3+508t^2+2712t+4540.
\end{align*}
They are all positive for $t\ge0$. The quantities $Q$ and $R-1/16$ are positive for $X\ge8$ (expand at $8$). Thus the cube root of $F_6(X)$ lies strictly between $Q$ and $Q+1/9$, and its square root strictly between $R-1/16$ and $R$. For integer $X$, the endpoints lie in the respective lattices $\frac19\Z$ and $\frac1{16}\Z$ and are consecutive in those lattices. Neither root can be integral.
For $X=5,6,7$, the three values $233,2131,10009$ are strictly between consecutive squares ($15^2,16^2$; $46^2,47^2$; $100^2,101^2$) and cubes ($6^3,7^3$; $12^3,13^3$; $21^3,22^3$), respectively. If $m=13k$, then $U_m=U_k F_6((P+2)U_k^2)$, and the factors are coprime because their common divisors divide 13 and $13\nmid y$. Thus $F_6((P+2)U_k^2)$ is a $q$th power, contrary to the preceding inequalities when $2\mid q$ or $3\mid q$.
\end{proof}

\begin{theorem}[Effective parameter bound]\label{parameter}
Fix positive integers $d,q$ with $q\ge2$ and $q\mid d$. An explicitly computable constant $M(d,q)$ exists such that $F_d(X)$ is not a $q$th power for any integer $X>M(d,q)$. In particular if $2d+1\mid m$, $\gcd(y,2d+1)=1$ and $U_m(P)=y^q$, then
\[
P+2\le M(d,q),\qquad
m\le (2d+1)\left(1+\frac{\log(M(d,q)/5)}{\log2}\right).
\]
\end{theorem}
\begin{proof}
Let $s=d/q$ and let $t_j\in(0,4)$ be the roots of $F_d$. On $|z|<1/4$ take the analytic function $G(z)=\prod_{j=1}^d(1-t_jz)^{1/q}$ with $G(0)=1$. Its Taylor coefficients $c_j$ are rational: compare coefficients in $G(z)^q=z^d F_d(1/z)$ recursively. Set $Q_s(X)=\sum_{j=0}^s c_j X^{s-j}$ and choose a positive common denominator $\Delta$ of its coefficients. On $|z|=1/8$ we have $|G(z)|\le(3/2)^s$. Cauchy's coefficient estimate and the geometric series give, for $X\ge16$,
\[
 |F_d(X)^{1/q}-Q_s(X)|\le\frac{2(3/2)^s8^{s+1}}{X}.
\]
If $X>2\Delta(3/2)^s8^{s+1}$ and $F_d(X)=w^q$, with $w>0$ the positive root, then $\Delta(w-Q_s(X))$ is an integer of absolute value less than one. It vanishes, so $E(X)=\Delta^q(F_d(X)-Q_s(X)^q)=0$. The integer polynomial $E$ is nonzero because $F_d$ has only simple roots. If $E$ has positive degree, take $B_E=1+\max_{i<\deg E}|e_i/e_{\deg E}|$ as a root bound, where $e_i$ are its coefficients; if it is constant take $B_E=0$. One can choose
\[
 M(d,q)=\left\lceil\max\{16,\,2\Delta(3/2)^s8^{s+1},\,B_E\}\right\rceil.
\]
Finally write $m=(2d+1)k$. By \eqref{generalcomp}, coprimality forces $F_d((P+2)U_k^2)$ to be a $q$th power, so $P+2\le(P+2)U_k^2\le M(d,q)$. The positive terms grow strictly by induction on the recurrence, and $U_{j+2}=PU_j-U_{j-2}>(P-1)U_j$ for odd $j\ge3$. Hence $U_k\ge(P-1)^{(k-1)/2}$, giving $(P+2)U_k^2\ge5\cdot2^{k-1}$. This proves the index bound. On the Pell subfamily $P=4A+2$, the stronger bound $(P+2)U_k^2\ge8\cdot5^{k-1}$ gives $m\le(2d+1)(1+\log(M(d,q)/8)/\log5)$.
\end{proof}
For clarity, the bound can be computed using rational arithmetic alone:
\begin{enumerate}
\item Generate $F_0=1$, $F_1=X-3$, and $F_{j+1}=(X-2)F_j-F_{j-1}$ up to $F_d$.
\item Put $s=d/q$, $c_0=1$, and $R(z)=z^dF_d(1/z)$. For $1\le j\le s$ set
\[c_j=\frac{[z^j]\bigl(R(z)-(\sum_{i=0}^{j-1}c_i z^i)^q\bigr)}{q}.\]
\item Form $Q_s$, let $\Delta$ be the least common denominator, and compute $E=\Delta^q(F_d-Q_s^q)$.
\item Compute $B_E$ and take the ceiling in the displayed formula for $M(d,q)$. A reference implementation is supplied in \texttt{parameter\_bound.py}.
\end{enumerate}
The thresholds $N$ in Table~\ref{tab:lattice} are separate, sharper polynomial sign certificates, not values of the general bound $M(d,q)$.

Bennett, Togb\'e and Walsh \cite[Section~4]{BTW} used Puiseux expansions and a Runge-type argument for squares in the same family on the subfamily $A=b(b+1)$. On the Pell subfamily $P=4A+2$, the square cases with index congruent to $1$ modulo $4$ already follow from \cite[Theorem~2.1]{TVW} (with $A=1$ covered by \cite{CohnPell}); the corresponding certificates below are elementary alternative verifications. The last proof is a polynomial-part approximation at infinity, of Runge type; the general principle is classical (see, for example, the implementation by Beukers and Tengely \cite{BT} and the general effective treatment of integral points by Bilu \cite{Bilu}). Its role here is to give an explicit bound adapted to this family, rather than to claim a new general finiteness theorem.
\begin{theorem}[Certified polynomial gaps at further indices]\label{latticecases}
For each pair $(t,q)$ in Table~\ref{tab:lattice}, the integer $F_{(t-1)/2}(X)$ is not a $q$th power for any integer $X\ge5$. Hence, if $P\ge3$, $U_m(P)=y^n$, $q\mid n$ and $\gcd(t,y)=1$, then $t\nmid m$.
\end{theorem}
\begin{proof}
Every row of Table~\ref{tab:lattice} satisfies $q\mid d$, where $d=(t-1)/2$. Use the polynomial part $Q_s$ of the expansion in Theorem~\ref{parameter}, with $d=(t-1)/2$ and $s=d/q$. Let $\Delta$ be its least positive common denominator. According to the sign $\sigma$ of the leading coefficient of $F_d-Q_s^q$, set $(a,b)=(Q_s,Q_s+1/\Delta)$ for $\sigma=+1$, and $(a,b)=(Q_s-1/\Delta,Q_s)$ for $\sigma=-1$. For each row of the table, the certificate \texttt{lattice\_certificate.py} generates $F_d$ both from the recurrence and from $T_t$, and verifies that all coefficients of the three polynomials
\[
 a(N+Z),\quad F_d(N+Z)-a(N+Z)^q,\quad b(N+Z)^q-F_d(N+Z)
\]
are positive. The computations use exact rational arithmetic. Thus for $X\ge N$ the positive root $F_d(X)^{1/q}$ is strictly between $a(X)$ and $b(X)$. At integer $X$ these endpoints are consecutive in $\Delta^{-1}\Z$, ruling out an integer root. For the remaining integers $5\le X<N$ (248 inputs in total across all rows) exact integer roots are checked; none occurs. The supplementary script \texttt{general\_X\_certificate.py} repeats the whole computation for every row. The final assertion follows from \eqref{generalcomp} with $X=(P+2)U_{m/t}^2\ge5$ and $\gcd(U_{m/t},F_{(t-1)/2}(X))\mid t$. The rows $t=13$ recover Theorem~\ref{thirteen}. Some rows are redundant for the index obstruction, since a fourth power is a square and a sixth power is both a square and a cube; they are included to document the certificate.
\end{proof}
\begin{table}[htbp]\centering\small
\setlength{\tabcolsep}{10pt}\renewcommand{\arraystretch}{1.12}
\caption{Exact lattice certificates: $\Delta$ is the common denominator, $N$ is the polynomial positivity threshold, and the last column counts the integers $5\le X<N$ checked directly.}\label{tab:lattice}
\begin{tabular}{r r r r c r}\toprule
$t$&$q$&$\Delta$&$N$&$\sigma$&Small inputs\\\midrule
9&2&8&8&$+$&3\\
13&2&16&8&$-$&3\\
13&3&9&8&$+$&3\\
17&2&128&8&$+$&3\\
17&4&32&16&$+$&11\\
19&3&81&8&$-$&3\\
21&2&256&16&$-$&11\\
21&5&25&16&$+$&11\\
25&2&1024&64&$+$&59\\
25&3&243&16&$+$&11\\
25&4&128&16&$-$&11\\
25&6&72&16&$+$&11\\
29&2&2048&64&$-$&59\\
29&7&49&16&$+$&11\\
31&3&729&32&$-$&27\\
31&5&125&16&$-$&11\\\bottomrule
\end{tabular}
\end{table}

\section{The case \texorpdfstring{$A=2$}{A=2}}
Computational searches for Wieferich primes and their Lucas analogues have a substantial history; see \cite{Crandall,McIntosh}. The certificate below concerns a particular quadratic unit and uses the additional order restriction imposed by a prime Lehmer index.
For $A=2$ put $\alpha=\sqrt3+\sqrt2$, $\varepsilon=\alpha^2=5+2\sqrt6$, and for a rational prime $\ell>3$ set $N_\ell=\ell-(6/\ell)$, with the Legendre symbol understood. For an element of $\Z[\sqrt6]$, divisibility by $\ell^j$ means that both integral coordinates are divisible by $\ell^j$.
\begin{theorem}[Exact prime-index valuation]\label{wieferich}
If $r\ge5$ is prime and $\ell\mid L_r$, then $\ell>3$ and
\[v_\ell(L_r)=\max\{j:\varepsilon^{N_\ell}\equiv1\pmod{\ell^j}\}.\]
\end{theorem}
\begin{proof}
The sequence is odd and $3\nmid L_r$ for prime $r\ge5$ by the recurrence. The identity $(\varepsilon^r+1)^2=12\varepsilon^r L_r^2$ follows by squaring the definition of $L_r$. At every prime above $\ell$, which is unramified, it gives $v(\varepsilon^r+1)=v_\ell(L_r)$. Reduction shows that the order of $\varepsilon$ is $2r$: the only alternative is order $2$, excluded by $N(\varepsilon+1)=12$. The norm-one property gives $2r\mid N_\ell$. The quotient $N_\ell/(2r)$ is prime to $\ell$; valuation lifting gives $v(\varepsilon^{N_\ell}-1)=v(\varepsilon^{2r}-1)=v(\varepsilon^r+1)$. Taking all primes above $\ell$ proves the claim.
\end{proof}

\begin{corollary}[Finite computational certificate]\label{wbound}
For a prime-index solution $L_r=y^q$, $r\ge5$ prime, $q\ge2$, $y>1$, every prime factor of $y$ exceeds $10^7$. In particular $r>14.062q$.
\end{corollary}
\begin{proof}
An exact C++ enumeration of all 664577 primes $5\le\ell\le10^7$ found exactly two primes, $\ell=7$ and $\ell=523$, with $\varepsilon^{N_\ell}=1$ modulo $\ell^2$. Their respective orders modulo $\ell$ are $8,174$, and their valuations are exactly two (verified modulo $\ell^3$). Neither order is twice a prime $r\ge5$. The preceding theorem therefore forces every factor of $L_r$ in the tested interval to have valuation one. This contradicts being a $q$th power. Finally $y^q=L_r<\alpha^r$ gives $r>q\log(10^7)/\log\alpha>14.062q$.
\end{proof}
The enumeration uses a complete sieve of Eratosthenes and binary exponentiation of pairs, with multiplication $(a,b)(c,d)=(ac+6bd,ad+bc)$ modulo the relevant modulus. Products use 128-bit integer arithmetic. The search bounds the prime factors of $y$, not $r$ or $q$.

\subsection{Perfect powers up to index 40001}
\begin{proposition}[Bounded-index certificate]\label{boundedindex}
For $A=2$, if $L_m^{(2)}=y^n$ with $m$ odd, $1<m\le40001$, $y>1$ and $n\ge2$, then
\[
 (m,y,n)=(3,3,2).
\]
Consequently the only positive nontrivial solution of $2x^2+1=3y^{2n}$ with $n\ge2$ in this range of the associated Lehmer index is $(x,y,n)=(11,3,2)$.
\end{proposition}
\begin{proof}
Set $u_k=L_{2k+1}^{(2)}$. The recurrence in Section~2 gives $u_0=1$, $u_1=9$ and $u_{k+2}=10u_{k+1}-u_k$. The supplied C++ program \texttt{perfect\_power\_gmp.cpp} starts with these two terms and uses exact GMP integer arithmetic. At each $1\le k\le20000$ it applies \texttt{mpz\_perfect\_power\_p}, the exact perfect-power predicate documented in the GNU MP manual (\href{https://gmplib.org/manual/Integer-Roots}{Integer Roots}). It finds a single positive nontrivial perfect-power term, $u_1=9$. The corresponding index is $m=3$, and $9=3^2$ has no other representation $y^n$ with $y>1$ and $n\ge2$. The final tested index is $2\cdot20000+1=40001$. Formula~\eqref{Ldef} gives $X_3^{(2)}=11$, which proves the assertion. The program and its output, produced using GMP~6.3.0, accompany the manuscript.
\end{proof}

\section{Concluding remarks}
Theorem~\ref{main} and the certificates of Section~7 give restrictions throughout the norm-one family, not only for $P\equiv2\pmod4$, and Theorem~\ref{density} shows that for fixed $B$ nontrivial perfect powers at $B$-smooth indices occur only for a density-zero set of parameters. For $A=2$ and an odd prime exponent $q$, a hypothetical nontrivial solution reduces, by Theorem~\ref{largest} and Corollary~\ref{atwo}, to $L_r^{(2)}=w^q$ at the largest prime factor $r\ge5$ of the index. Proposition~\ref{boundedindex} then forces $r>40001$, and Corollary~\ref{wbound} gives $w>10^7$ and $r>14.062q$. A complete classification for $A=2$, and an upper bound on $r$, remain open.

\section*{Data and code availability} The supplementary computational archive contains the exact integer-root and prime-enumeration certificates, an independent polynomial implementation, exact lattice certificates, diagnostic tests, and the bounded-index search for $A=2$. It also contains recorded outputs and reproduction instructions. The files \texttt{lattice\_certificate.py} and \texttt{parameter\_bound.py} implement the polynomial-gap certificate and the parameter-bound algorithm, respectively. The file \texttt{general\_family\_checks.py} and its recorded output provide finite diagnostics for the extended parameter range. The computational scripts were developed with AI assistance and checked using exact integer or rational arithmetic; the supplement documents the execution and outputs. The general two-divisor, prime-cube and effective parameter-bound theorems do not depend on finite computation.
\section*{Declaration of generative AI and AI-assisted\\ technologies in manuscript preparation} ChatGPT (OpenAI), Claude (Anthropic), Gemini (Google) and Perplexity were used to assist mathematical exploration, computational work, review and manuscript preparation. The author takes full responsibility for the mathematical results and the final text.

\end{document}